\documentclass[a4paper,reqno,11pt]{amsart}

\newfont{\cyr}{wncyr10 scaled 1100}

\usepackage[left=2.7cm,right=2.7cm,top=3.5cm,bottom=3cm]{geometry}

\usepackage{amsthm,amssymb,amsmath,amsfonts,mathrsfs,amscd}
\usepackage{mathtools}
\usepackage{extarrows}
\usepackage[latin1]{inputenc}
\usepackage[all]{xy}
\usepackage{latexsym}
\usepackage{longtable}
\usepackage{xcolor}
\usepackage{comment}
\usepackage[shortlabels]{enumitem}
\usepackage{setspace}
\setdisplayskipstretch{}
\usepackage{multirow}
\usepackage{xcolor,colortbl}
\usepackage{changepage}
\usepackage{float}
\usepackage{tikz-cd}
\usepackage[colorlinks=true,
            linkcolor=black,
            citecolor=black,
            urlcolor=black]{hyperref}

\usepackage[backend=biber,style=alphabetic,maxnames=99,minnames=99, sorting=nyt]{biblatex}
\AtBeginBibliography{\footnotesize}

\theoremstyle{plain}
\newtheorem{theorem}{Theorem}[section]
\newtheorem{corollary}[theorem]{Corollary}
\newtheorem{lemma}[theorem]{Lemma}
\newtheorem{proposition}[theorem]{Proposition}

\theoremstyle{definition}
\newtheorem{definition}[theorem]{Definition}

\newtheorem{examplewr}[theorem]{Example}
\newtheorem{assumption}[theorem]{Assumption}

\theoremstyle{remark}
\newtheorem{obswr}[theorem]{Observation}
\newtheorem{remarkwr}[theorem]{Remark}

\definecolor{Gray}{gray}{0.85}
\definecolor{LightCyan}{rgb}{0.88,1,1}

\newcolumntype{g}{>{\columncolor{Gray}}c}
\newcolumntype{y}{>{\columncolor{LightCyan}}c}
\newcolumntype{o}{>{\columncolor{pink}}c}

\newenvironment{remark}{\begin{remarkwr}\begin{upshape}}{\end{upshape}\end{remarkwr}}

\newcommand{\cO}{{\mathcal O}}

\newcommand{\Z}{\mathbb{Z}}
\newcommand{\Q}{\mathbb{Q}}
\newcommand{\R}{\mathbb{R}}
\newcommand{\C}{\mathbb{C}}

\newcommand{\SL}{\mathrm{SL}}

\newcommand{\Norm}{\mathrm{N}}

\newcommand{\Gal}{\mathrm{Gal\,}}

\newcommand{\ord}{\mathrm{ord}}

\newcommand{\fp}{\mathfrak{p}}
\newcommand{\fP}{\mathfrak{P}}

\newcommand{\into}{\hookrightarrow}

\newcommand{\too}{\longrightarrow}								
\newcommand{\mapstoo}{\longmapsto}

\DeclareRobustCommand\ontoo{\relbar\joinrel\twoheadrightarrow}

\makeatletter
\newsavebox{\@brx}
\newcommand{\llangle}[1][]{\savebox{\@brx}{\(\m@th{#1\langle}\)}%
  \mathopen{\copy\@brx\kern-0.5\wd\@brx\usebox{\@brx}}}
\newcommand{\rrangle}[1][]{\savebox{\@brx}{\(\m@th{#1\rangle}\)}%
  \mathclose{\copy\@brx\kern-0.5\wd\@brx\usebox{\@brx}}}
\makeatother

\begin{document}

\title[Explicit class field theory for totally real fields via $p$-adic $\zeta$-functions]{Explicit class field theory for totally real fields \\ via $p$-adic $\zeta$-functions}


\author{Mart\'{\i} Roset}
\author{Peter Xu}


\address{M.~R.:  ETH Z\"urich, Z\"urich, Switzerland}
\email{marti.rosetijulia@math.ethz.ch}
\address{P.~X.: UCLA, Los Angeles, USA}
\email{peterx@math.ucla.edu}


\begin{abstract}
	We prove that the maximal abelian extension of any totally real field $F$ of degree $d \geq 2$ can be constructed using Gross--Stark $p$-units for $p$ totally split in $F$, which can be expressed in terms of the exponential of the derivative of a $p$-adic $\zeta$-function. This provides a new approach to explicit class field theory for totally real fields, realizing a $p$-adic version of Stark's strategy for this problem via $\zeta$-functions.
    
    For totally real fields that are cyclic over $\Q$ and $p$ inert, we also show that suitable Galois conjugates of Gross--Stark $p$-units lie in $\Q_p$, which provides new formulas for Gross--Stark units in this setting in terms of derivatives of $p$-adic $\zeta$-functions. 
\end{abstract}

\maketitle

\tableofcontents

\section{Introduction}

Class field theory describes the structure of the maximal abelian extension of a number field $F$ in terms of the arithmetic data of the field. \emph{Explicit} class field theory aims to give computable formulas for generators of this abelian extension in terms of data associated to $F$. For example, when $F=\Q$, abelian extensions are generated by the roots of unity. When $F$ is imaginary quadratic, a similar theory exists using \emph{elliptic units}, which arise as values of modular units at CM points corresponding to $F$. Inspired by these cases, where the generators appear as values of analytic functions, Hilbert included the problem of analytically constructing the maximal abelian extension of any number field as the twelfth problem on his famous list.

More recently, explicit class field theory has been established for totally real fields. In this case, the analogues of the roots of unity and elliptic units are the \emph{Brumer--Stark units}, which, despite the name, are actually $\fp$-units for various primes $\fp$ of $F$. Their existence was conjectured by Brumer and proven by Dasgupta, Kakde, Silliman, and Wang in \cite{DKBrumerStark} and \cite{DKSW}. Dasgupta and Kakde then showed in \cite{DKExplicitCFT} that their results lead to $p$-adic analytic formulas for generators of arbitrary abelian extensions of $F$ by proving the $p$-part of Gross's tower of fields conjecture. These formulas had previously been conjectured in articles of Darmon--Dasgupta \cite{DD} and Chapdelaine \cite{chapdelaine2009punits} for real quadratic fields, and Dasgupta \cite{DasguptaShintani} for general totally real fields. Darmon--Pozzi--Vonk also independently proved a $p$-adic analytic formula for Brumer--Stark $p$-units in the narrow Hilbert class field of real \emph{quadratic} fields, for primes $p$ \emph{inert} in $F$ in their work on rigid cocycles in \cite{DPV2}. 

Both the formulas proven by Dasgupta--Kakde and by Darmon--Pozzi--Vonk are refinements of the so-called \emph{rank-one Gross--Stark conjecture}. This conjecture, settled in \cite{DDP} and \cite{Ventullo}, expresses the local norm of certain Brumer--Stark units, called Gross--Stark units, in terms of derivatives of $p$-adic $\zeta$-functions. 

In this article, we show that for totally real fields $F$ of degree $d \geq 2$, their maximal abelian extension $F^{\mathrm{ab}}$ can be constructed using Gross--Stark $p$-units for $p$ totally split in $F$, which can be expressed in terms of the exponential of the derivative of  a $p$-adic $\zeta$-function. In particular, this realizes a $p$-adic analogue of Stark and Tate's original strategy for the explicit class field theory of totally real fields using derivatives of complex $\zeta$-functions (see \cite{Tate_OnStarkConj}, \cite{Roblot2000}), with the role of the rank-one abelian (archimedean) Stark conjecture replaced by the rank-one Gross--Stark conjecture. This demonstrates that explicit class field theory for totally real fields can be realized with \emph{only} the rank-one Gross--Stark conjecture (which is considerably simpler to formulate and prove), and does not require the Brumer--Stark conjecture or Gross's tower of fields conjecture as in previous treatments of the problem.

We additionally explain another formula for Gross--Stark units for $F/\Q$  cyclic and $p$ inert in terms of derivatives of $p$-adic $\zeta$-functions, which simplifies the formulas for (a suitable conjugate of) Gross--Stark units obtained by \cite{DPV2} and \cite{DasguptaShintani}. This formula motivated the authors to search for a construction of the maximal abelian extension of totally real fields using only $p$-adic $\zeta$-functions, which led to the main result of this paper.

\subsection{Brumer--Stark and Gross--Stark conjectures}\label{sec: Brumer--Stark, Gross--Stark, and statement} Let $F$ be a totally real field of degree $d \geq 2$. Let $H$ be a finite abelian extension of $F$ with $G\coloneq \Gal(H/F)$. Let $\mathfrak p$ be a finite prime of $F$ that splits completely in $H$ and let $p$ be the rational prime below it.

Let $S$ be a finite set of primes of $F$ such that it contains $\mathfrak p$, all the archimedean primes, and those ramifying in $H$, and let $R \coloneq S - \{ \mathfrak p\}$. For $\sigma \in G$, consider the partial  zeta function
\[
\zeta_R(H/F, \sigma, s) := \sum_{\substack{(\mathfrak a, R) = 1 \\ \sigma_\mathfrak a = \sigma} } \Norm \mathfrak a^{-s}.
\] 
Here, the sum is over ideals $\mathfrak a$ of $\cO_F$ that are prime to $R$ and such that the associated Frobenius $\sigma_{\mathfrak a}$ in $G$ is equal to $\sigma$. The sum converges for $s \in \C$ with $\mathrm{Re}(s) > 1$ and has a meromorphic continuation to all of $\C$, regular outside $s = 1$, which we denote by the same symbol. 

Let $T$ be a finite set of primes of $F$ disjoint from $S$ and define the partial zeta function attached to $S$ and $T$ via the group ring equation
\[
\sum_{\sigma \in G } \zeta_{S,T}(H/F, \sigma, s)[\sigma] = \prod_{\eta \in T} ( 1 - [\sigma_\eta] \Norm \eta^{1- s}) \sum_{\sigma \in G} \zeta_S(H/F, \sigma, s)[\sigma]. 
\]
We define $\zeta_{R,T}(H/F,\sigma,s)$ analogously.
\begin{assumption}\label{assumption on T}
Suppose here and for the rest of the paper that $T$ contains at least two primes of different residue characteristic, or at least one prime above a rational prime $\ell$ with absolute ramification degree at most $\ell - 2$.
\end{assumption}
Then, $\zeta_{R, T}(H/F, \sigma, 0) \in \Z$ for every $\sigma \in G$ and the Brumer--Stark conjecture states that these values control the $p$-adic valuation of a $\mathfrak p$-unit in $H$. More precisely, let
\[
\cO_H[1/\mathfrak p]^\times_- \coloneq \left\{ x \in H^\times \mid \lvert x \rvert_{\mathfrak Q} = 1 \ \forall \mathfrak Q \nmid \fp \right\},
\]
where $\mathfrak Q$ runs over all archimedean and non-archimedean primes of $H$ not dividing $\fp$. Fix a prime ideal $\mathfrak{P}$ of $H$ above $\mathfrak p$. Then, the following result follows from the work of Dasgupta, Kakde, Silliman, and Wang \cite{DKBrumerStark}, \cite{DKSW}. To simplify the exposition, we will assume here and for the rest of the paper that $H$ is a CM field.
\begin{theorem}\label{thm: Brumer--Stark}
	There exists a unique $u_{\mathfrak P, S, T}(H) \in \cO_H[1/\mathfrak p]_-^\times$ such that $u_{\mathfrak P, S,T}(H) \equiv 1 \mod T$ and  
	\begin{equation}\label{eq: condition Brumer--Stark}
	\ord_{\mathfrak P}(\sigma(u_{\mathfrak P, S, T}(H))) = \zeta_{R, T}(H/F,\sigma, 0) \text{ for all } \sigma \in G.
	\end{equation}
\end{theorem}

Suppose now that in addition $S$ contains all primes of $F$ above $p$. Under this condition, the Brumer--Stark units are often called Gross--Stark units. By Deligne--Ribet and Cassou-Nogu\`es, \cite{DR}, \cite{CassouNogues}, there is a $p$-adic analytic function $\zeta_{p,S, T}(H/F, \sigma  , s)$ on $\Z_p$ such that 
\[
\zeta_{p,S,T}(H/F,\sigma, k) = \zeta_{S,T}(H/F, \sigma, k) \ \text{ for $k \in \Z_{\leq 0}$ with $k \equiv 0 \mod [F(\mu_{2p}) : F].$}
\]
When some of the data attached to $u_{\mathfrak P, S,T}(H)$ or to ($p$-adic) $\zeta$-functions is clear from the context, we will remove it from the notation.

Since $\fp$ splits completely in $H/F$, we have $\zeta_{S,T}(\sigma, s) = (1 - \Norm \fp^{-s}) \zeta_{R,T}(\sigma,s).$
Thus, $\zeta_{p, S,T}(\sigma, 0) = \zeta_{S,T}(\sigma, 0) = 0$. In \cite{Gross1981padicL}, Gross conjectured that the derivatives of $p$-adic partial zeta functions were related to local norms of Gross--Stark units. More precisely, since $\fp$ splits completely in $H$, we then have the inclusions $H \subset H_\fP = F_\fp$. Let $\log_p\colon F_\fp^\times \to F_\fp$ be the $p$-adic logarithm such that $\log_p(p) = 0$.
\begin{theorem}\label{thm: Gross--Stark}
	Consider the same notation as above and let $u_{\mathfrak P, S, T} \in \cO_H[1/\mathfrak p]^\times_-$ be as in Theorem \ref{thm: Brumer--Stark}. We have
	\[
	\zeta_{p, S, T}'(\sigma, 0) = -\log_p\Norm_{F_\mathfrak{p} / \Q_p } (\sigma(  u_{\mathfrak P, S, T} ) ) \text{ for all } \sigma \in G.
	\]
\end{theorem}
\begin{remark}\label{rmk: on the rational Gross--Stark}
This theorem was proven by Darmon, Dasgupta, Pollack, and Ventullo in \cite{DDP}, \cite{Ventullo}. It is worth mentioning that their proof ensures the existence of $u_{\mathfrak P, S, T} \in \cO_H[1/\mathfrak p]^\times_- \otimes \Q$ satisfying \eqref{eq: condition Brumer--Stark} and this formula for arbitrary $H/F$ abelian. This is called the rational rank-one Gross--Stark conjecture. It is the proof of Brumer--Stark mentioned above that ensures that when $H$ is CM, $u_{\mathfrak P, S, T}$ can be chosen to be in $\cO_H[1/\mathfrak p]^\times_-$.  
\end{remark}

In the same paper where Gross conjectured this statement, he observed the following application of it to explicit class field theory, see \cite[Proposition 3.14]{Gross1981padicL}. If $F_{\fp} = \Q_p$, the local norm appearing in the theorem above is the identity map, and we obtain a $p$-adic analytic construction of $u_{\mathfrak P, S ,T}$ which can be written as follows. Denote by $\exp_p$ the $p$-adic exponential.

\begin{corollary}\label{cor: formula GS units when F_fp = Qp}
    Consider the same notation as above and suppose that $F_{\fp} = \Q_p$. Then, viewed as elements in $H_\mathfrak P = F_{\fp} = \Q_p$, we have, up to roots of unity in $\Q_p^\times$,
    \[
    \sigma(u_{\mathfrak P, S, T}) = p^{\zeta_{R,T}(\sigma, 0)}\exp_p\left( -\zeta_{p,S,T}'(\sigma, 0) \right) \text{ for all } \sigma \in G.
    \]
\end{corollary}

\subsection{Construction of the maximal abelian extension of totally real fields}

Let $F$ be an arbitrary totally real field of degree $d \geq 2$. The main result of the paper is that the formula of Gross in Corollary \ref{cor: formula GS units when F_fp = Qp} suffices to give an analytic construction of the maximal abelian extension of $F$. We proceed to outline it.

Following the same strategy as Dasgupta and Kakde, the construction of $F^{\mathrm{ab}}$ reduces to constructing explicitly all CM fields $H$ such that $\Gal(H/F)$ is a finite cyclic group. This observation, together with Corollary \ref{cor: formula GS units when F_fp = Qp}, motivates the following definition. 

\begin{definition}
	A pair $(H,p)$ is called admissible if: 
	\begin{enumerate}
		\item $H$ is a CM field with $H/F$ Galois cyclic.
		\item $p$ is an odd rational prime that splits completely in $F$ as $p\cO_F= \mathfrak p_1\cdots \mathfrak p_d$, does not ramify in $H$, and if $c \in \Gal(H/F)$ denotes complex conjugation, we have
		\[
		\sigma_{\mathfrak p_1} = 1, \ \sigma_{\mathfrak p_i} = c \ \text{ for all $i = 2, \dots, d$}.
		\]
	\end{enumerate}
	We say that a field $H$ is admissible if there exists a rational prime $p$ such that $(H,p)$ is an admissible pair.
\end{definition}

Observe that if $(H,p)$ is admissible, and $p\cO_F = \mathfrak p_1 \cdots \mathfrak p_d$ is as above, it follows that the only prime in 
\[
S \coloneq \{ \mathfrak p \mid p\} \cup \{v \mid \infty\} \cup \mathrm{Ram}(H/F)
\]
that splits completely in $H/F$ is $\mathfrak p_1$. Let $T$ be any auxiliary set of primes disjoint from $S$ and satisfying Assumption \ref{assumption on T}. If we fix a prime $\mathfrak P_H$ of $H$ above $\mathfrak p_1$, we can consider the Gross--Stark unit $u_{\mathfrak P_H}(H) \coloneq u_{\mathfrak P_H, S, T}(H) \in H$. It is a result of Tate that for cyclic CM extensions 
\begin{equation}
	H = F(u_{\mathfrak P_H}(H)^t) \text{ for every $t \in \Z_{\geq 1}$}.
\end{equation}
Moreover, since $H_{\mathfrak P_H} = F_{\fp_1} = \Q_p$, it follows from Corollary \ref{cor: formula GS units when F_fp = Qp} that $u_{\mathfrak P_H}$ (and all its $\Gal(H/F)$-conjugates) can be written in terms of the derivatives of $p$-adic $\zeta$-functions (up to a root of unity in $\Q_p$). 

Finally, by showing that every CM field $H$ such that $H/F$ is Galois cyclic is contained in the compositum of three cyclic CM fields that are admissible (see Proposition \ref{prop: CM cyclic extensions contained in composite of admissible ones}), we deduce the main result. 
\begin{theorem}\label{thm: main intro}
	Let $\alpha_1 = -1, \dots , \alpha_d \in F^\times$ be sign spanning. We have 
	\begin{equation}\label{eq: expression for Fab intro}
		\begin{split}
			F^{\mathrm{ab}} & = F\left(\sqrt{\alpha_1} , \dots, \sqrt{\alpha_{d}}, \{ u_{\mathfrak P_H}(H) \}_{H}  \right) \\ & = F\left(\sqrt{\alpha_1} , \dots, \sqrt{\alpha_d}, \{ \exp_{p_H}(-\zeta_{p_H}'(H/F,1, 0)) \}_H\right),
		\end{split}
	\end{equation}
	where $H$ runs over all admissible fields and, for every such field, $p_H$ is a fixed rational prime so that $(H,p_H)$ is an admissible pair.
\end{theorem}

This provides an approach to constructing $F^{\mathrm{ab}}$ using only $p$-adic $\zeta$-functions. Moreover, after raising these units to a suitable explicit power, the construction depends only on the rational Gross--Stark conjecture, as explained in the appendix. This implies that explicit class field theory for totally real fields can be obtained from the deformation theory techniques used in \cite{DDP} to study $p$-adic families of Hilbert modular forms of parallel weight. In particular, it bypasses the more delicate refinements of these techniques of \cite{DPV2}, \cite{DKBrumerStark}, \cite{DKExplicitCFT} that appear in the previous proofs of explicit formulas for Gross--Stark units (such as anti-parallel weight deformations or the deformations used to prove the Brumer--Stark conjecture and Gross's tower of fields conjecture).

\begin{remark}
    Let $K$ be a finite abelian extension of $F$ containing $\{ \sqrt{\alpha_i}\}_{i = 1}^d$ for $\{ \alpha_i\}_{i = 1}^d$ sign spanning.
    In the body of the paper (see Corollary \ref{cor: construction finite abelian extension only 1 prime}) we also adapt the  construction of $F^{\mathrm{ab}}$ to obtain explicit generators for $K$ over $F$ using a single suitably chosen rational prime $p$, which might be useful for explicit computations.
\end{remark}
\begin{remark}
    For real quadratic fields, Tangedal and Young \cite{TY13} used derivatives of $p$-adic partial zeta functions at split primes to compute Gross--Stark units and construct certain abelian extensions explicitly. For general
    totally real fields, Lauder and Vonk \cite{LV} developed an algorithm for computing the relevant $p$-adic $L$-functions using diagonal restrictions of Hilbert modular forms. It could be interesting to use these algorithms to compute explicit examples of the generators in Corollary \ref{cor: construction finite abelian extension only 1 prime}.
\end{remark}

\subsection{Rationality of Gross--Stark units for $F$ cyclic over $\Q$}

Suppose $F$ is Galois cyclic over $\Q$ and $H$ is Galois over $\Q$. Suppose that $p$ is a rational prime inert in $F$ for which $\mathfrak p = p\cO_F$ splits completely in $H$. Let $S$ and $T$ be as above, but assume in addition that  they are $\Gal(F/\Q)$-stable. Observe that in this setting, $F_\mathfrak p \neq \Q_p$. Still, our second result is that it is possible to calculate $u_{\mathfrak P, S,T} \in H \subset H_{\fP}$ explicitly in terms only of $p$-adic $L$-functions. More precisely:

\begin{theorem}\label{thm: main}
	Consider the same notation as above. If $\sigma \in \Gal(H/F)$ is fixed by the conjugation action of $\Gal(F/\Q)$, then the image of $\sigma(u_{\mathfrak P, S ,T })$ in $H_{\mathfrak P}$ belongs to $\Q_p$.
	
	Moreover, for such $\sigma \in \Gal(H/F)$, we have, up to roots of unity in $\Q_p^\times$, 
	\[
	\sigma(u_{\mathfrak P, S, T}) = p^{\zeta_{R, T}(\sigma, 0)} \exp_p\left(  -\frac{1}{[F:\Q]}\zeta_{p, S, T}'(\sigma , 0)     \right).
	\]
\end{theorem} 

Observe that the theorem gives an explicit formula for (a suitable conjugate of) the Gross--Stark units considered in \cite{DPV2}, which belong to the narrow Hilbert class field of a real quadratic field. In fact, it extends the type of Gross--Stark units that can be obtained in \cite{DPV2}, allowing ramification. 

Theorem \ref{thm: main} was used in \cite{RX1} to provide theoretical evidence of a conjectural automorphic formula for Gross--Stark units using rigid classes. Several other cohomological approaches to formulas for Gross--Stark units using Eisenstein cocycles for $\SL_d$ can be found in \cite{CharolloisDasgupta2014, CharolloisDasguptaGreenberg2015,DasguptaSpiess2018,DasguptaSpiess2019,DHS}.

\subsection{Structure of the paper} In Section \ref{sec: Construction of Fab}, we construct $F^{\mathrm{ab}}$ for any totally real field of degree $d \geq 2$ in terms of derivatives of $p$-adic $\zeta$-functions, proving Theorem \ref{thm: main intro}. We conclude Section \ref{sec: Construction of Fab} by outlining a variation of our approach that yields a systematic construction of finite abelian extensions of $F$ using only one rational prime $p$. In Section \ref{sec: The Gross--Stark unit u is in Qp}, we prove Theorem \ref{thm: main}, which gives an explicit formula for Gross--Stark units in the case $F/\Q$ cyclic and $p$ inert in terms of $p$-adic $\zeta$-functions. The paper ends with an appendix, where we justify that to construct $F^{\mathrm{ab}}$ it is enough to rely on the rational Gross--Stark conjecture, without invoking the proof of the Brumer--Stark conjecture.

\subsection{Acknowledgments}

We would like to thank Pierre Charollois, Henri Darmon, Lennart Gehrmann, and Jan Vonk for interesting discussions and advice on this topic. We are also thankful to Mateo Crabit for his advice when performing numerical computations and to H\r{a}vard Damm-Johnsen, Max Fleischer, and Yijia Liu for publicly sharing their algorithms for computing Gross--Stark units for real quadratic fields (\cite{Crabit}, \cite{Damm--Johnsen}). These numerical calculations motivated the theorems presented in this manuscript. 

\subsection{AI use statement}

Following the disclosure recommendations of the Leiden Declaration on Artificial Intelligence and Mathematics, we describe the use of AI in this work.

The $\Q_p$-rationality and the formula for Gross--Stark units at inert primes when $F/\Q$ is cyclic (Theorem~\ref{thm: formula for GS units in terms of zeta_p'}) were obtained without AI assistance. From there, we also developed an initial construction of the maximal subextension of $F^{\mathrm{ab}}$ unramified at the primes dividing $\mathrm{disc}(F)$, for real quadratic $F$ without AI assistance. We subsequently used ChatGPT Astra to explore a refinement of our construction, with the aim of constructing $F^{\mathrm{ab}}$ for real quadratic fields. These exchanges led to a strategy applicable to arbitrary totally real fields resulting in Theorem \ref{thm: main intro}. We also used ChatGPT Astra for proofreading, checking, and general consultation. The authors take full responsibility for the correctness of the results, the proofs, and the attribution of prior work.

\subsection{Notation}
Unless stated otherwise, we use the following notation for the rest of the paper. Let $F$ be a totally real field of degree $d \geq 2$, let $H$ be a CM field with $H/F$ Galois abelian and $G \coloneq \Gal(H/F)$. We denote by $S_{\mathrm{ram}}(H/F)$ the set of finite places of $F$ that ramify in $H$, and by $S_\infty(F)$ the set of infinite places of $F$. Finally, we say that a set of places $S$ of $F$ is \emph{minimal} with respect to $H/F$ if it is equal to $S_{\mathrm{min}}(H/F) \coloneq S_{\mathrm{ram}}(H/F) \cup S_\infty(F)$.

We fix once and for all an algebraic closure $\bar{\Q}$ of $\Q$. For every prime ideal $\mathfrak p$ of $F$ that splits completely in $H$, let $p$ be the rational prime below $\mathfrak p$. We fix a prime ideal $\mathfrak P$ of $H$ above $\fp$. Finally, we will also fix here and for the rest of the paper an embedding $\bar{\Q} \into \bar{\Q}_p$ inducing the prime $\mathfrak P$ on $H$, and hence $\mathfrak p$ on $F$. These choices are made separately for each pair
$(H,\mathfrak p)$ and kept fixed throughout the paper.

\section{Construction of the maximal abelian extension of totally real fields}\label{sec: Construction of Fab}

In this section, we construct the maximal abelian extension $F^{\mathrm{ab}}$ of any totally real field $F$ of degree $d \geq 2$ using derivatives of $p$-adic $\zeta$-functions (for varying rational primes $p$). We then adapt this construction
to obtain explicit generators for a finite abelian extension $K/F$ using a single suitably chosen rational prime $p$, depending on $K$. 

\subsection{Construction of $F^{\mathrm{ab}}$}

The first step of the construction, which is explained in the next two lemmas, is the same as the one in \cite{DKExplicitCFT}. It consists in reducing the problem of constructing $F^{\mathrm{ab}}$ to constructing all CM fields $H$ such that $\Gal(H/F)$ is cyclic. 

\begin{lemma}\label{lemma: from CM to CM cyclic}
	Suppose that $H$ is a CM field such that $H/F$ is abelian. Then, $H$ is the compositum of all the CM subfields $F \subset H' \subset H$ such that $\Gal(H'/F)$ is cyclic.
\end{lemma}
\begin{proof}
	See \cite[Lemma 2.4]{DKExplicitCFT}.
\end{proof}
To pass from CM to arbitrary abelian extensions, denote by $\sigma_1, \dots, \sigma_d$ the embeddings of $F$ into $\R$, and consider the sign morphism
\begin{equation}\label{eq: sgn map}
	\mathrm{sgn} \colon F^\times \too \{ \pm 1\}^d, \ x \mapstoo \left(\mathrm{sign}(\sigma_1(x)), \dots, \mathrm{sign}(\sigma_d(x))\right).
\end{equation}
Fix $\alpha_1 = -1, \alpha_2, \dots, \alpha_d \in F^\times$ to be elements that are sign spanning, i.e. $\{\mathrm{sgn}(\alpha_i)\}_i$ generate $\{ \pm1\}^d$.
\begin{lemma}\label{lemma: from CM to general abelian extensions}
	Let $K$ be a finite abelian extension of $F$. Suppose that $\sqrt{\alpha_i} \in K$ for every $i$. Let $H$ be the maximal CM extension of $F$ contained in $K$. Then
	\[
	K = H(\sqrt{\alpha_1}, \dots ,\sqrt{\alpha_d}).
	\]
\end{lemma}
\begin{proof}
	See \cite[Lemma 2.5]{DKExplicitCFT}.  
\end{proof}

In view of the previous two lemmas, we focus our attention on constructing CM fields $H$ such that $\Gal(H/F)$ is cyclic. The next proposition, which is due to Tate, characterizes when (powers of) Gross--Stark units generate CM cyclic extensions of $F$.
\begin{proposition}\label{prop: power of Brumer-Stark generates cyclic CM abelian extn of F}
	Let $H/F$ be a cyclic CM extension such that the finite prime $\fp$ of $F$ splits completely in $H$. Let $\mathfrak P$ be a prime of $H$ above $\mathfrak p$, and let $p$ be the rational prime below it. Suppose $S$ is a finite set of places of $F$ containing $S_{\mathrm{min}}(H/F) \cup \{\mathfrak p' \mid p \}$. Let $T$ be a set of places disjoint from $S$ satisfying Assumption \ref{assumption on T}. Let $u_{\mathfrak P, S, T}$ be the corresponding Gross--Stark unit in $H$. Suppose that $\mathfrak p$ is the only finite prime in $S$ that splits completely in $H$. Then,
	\[ 
	H = F((u_{\mathfrak P, S, T})^t) \  \text{ for every $t \in \Z_{\geq 1}$}.
	\]
\end{proposition}
\begin{proof}
	This is \cite[Remarque 2.3 Chap. IV]{Tate_OnStarkConj}. See also Lemma 2.3 and Remark 2.8 of \cite{DKExplicitCFT}. There, it is assumed that $S - \{ \mathfrak p\}$ is minimal for $H/F$, but it can be seen from the proof that it is enough to assume that $S - \{ \fp \}$ does not contain any finite prime splitting completely in $H$.
\end{proof}

The previous proposition and Corollary \ref{cor: formula GS units when F_fp = Qp} motivate the definition of admissible pairs $(H, p)$ given below. It aims to describe some CM cyclic extensions of $F$ which are generated by Gross--Stark units that admit a formula in terms of $p$-adic $\zeta$-functions.

\begin{definition}
	A pair $(H,p)$ is called admissible if: 
	\begin{enumerate}
		\item $H$ is a CM field with $H/F$ Galois cyclic.
		\item $p$ is an odd rational prime that splits completely in $F$ as $p\cO_F= \mathfrak p_1\cdots \mathfrak p_d$, does not ramify in $H$, and if $c \in \Gal(H/F)$ denotes complex conjugation, we have
		\[
		\sigma_{\mathfrak p_1} = 1, \ \sigma_{\mathfrak p_i} = c \ \text{ for all $i = 2, \dots, d$}.
		\]
	\end{enumerate}
	We say that a field $H$ is admissible if there exists a rational prime $p$ such that $(H,p)$ is an admissible pair.
\end{definition}

Observe that if $(H,p)$ is admissible, and $p\cO_F = \mathfrak p_1 \cdots \mathfrak p_d$ is as above, it follows that the only prime in 
\[
S \coloneq \{ \mathfrak p \mid p\} \cup S_{\mathrm{min}}(H/F) 
\]
that splits completely in $H/F$ is $\mathfrak p_1$. Let $T$ be any auxiliary set of primes disjoint from $S$ and satisfying Assumption \ref{assumption on T}. If we fix a prime $\mathfrak P_H$ of $H$ above $\mathfrak p_1$, the Gross--Stark unit $u_{\mathfrak P_H}(H) \coloneq u_{\mathfrak P_H, S, T}(H) \in H$ satisfies 
\begin{equation}\label{eq: H = F(u) for H admissible}
	H = F(u_{\mathfrak P_H}(H)^t) \text{ for every $t \in \Z_{\geq 1}$}
\end{equation}
by Proposition \ref{prop: power of Brumer-Stark generates cyclic CM abelian extn of F}. Moreover, since $H_{\mathfrak P_H} = F_{\fp_1} = \Q_p$, it follows from Corollary \ref{cor: formula GS units when F_fp = Qp} that $u_{\mathfrak P_H}$ (and all its $\Gal(H/F)$-conjugates) can be written in terms of the derivative of a $p$-adic $\zeta$-function (up to a root of unity in $\Q_p^\times$).

\begin{definition}\label{def: fixing GS unit for admissible pairs}
	For every admissible pair $(H,p_H)$ consider the same notation as above and fix the Gross--Stark unit $u_{\mathfrak P_H}(H) \coloneq u_{\mathfrak P_H, S,T}(H) \in H$.
\end{definition}

The remaining part of the construction of $F^{\mathrm{ab}}$ consists in proving that every CM cyclic extension of $F$ is contained in the compositum of cyclic CM extensions that are admissible for some rational prime. For this, it is convenient to describe cyclic extensions using continuous finite order characters of $\Gal(\bar{F}/F)$. Given such a character $\chi\colon \Gal(\bar{F}/F) \to \C^\times$, we denote by $H_\chi/F$ the abelian extension of $F$ cut out by $\chi$, that is $\ker(\chi) = \Gal(\bar{F}/H_\chi)$. Observe that $H_\chi$ is always cyclic over $F$. Moreover, if $\chi$ is totally odd (i.e. the value of $\chi$ at every complex conjugation is equal to $-1$) then $H_\chi$ is a CM field.

\begin{lemma}\label{lemma: odd quadratic character}
	There exists a totally odd quadratic character $\eta\colon \Gal(\bar{F}/F) \ontoo \{ \pm 1\} \subset \C^\times$ and an odd rational prime $q$ such that $(H_\eta,q)$ is an admissible pair. 
\end{lemma}
\begin{proof}
	Choose an odd rational prime $q$ that splits completely in $F$
	\[
	q\cO_F = \mathfrak q_1 \cdots \mathfrak q_d.
	\]
	Therefore, $\cO_F/\mathfrak q_i \simeq \Z/q\Z$ for every $i$. Fix $r \in \Z/q\Z$ a quadratic non-residue. By the Chinese remainder theorem, we can fix $a \in \cO_F$ totally negative such that
	\[
	a \equiv 1 \mod \mathfrak q_1, \ a \equiv r \mod \mathfrak q_i \ \text{ for  $i \geq 2$}.
	\]
	Consider the quadratic character 
	\[
	\eta\colon \Gal(\bar{F}/F) \ontoo \Gal(F(\sqrt{a})/F) \xlongrightarrow{\sim} \{ \pm 1\} \subset \C^\times.
	\]
	Then, $H_\eta \coloneq F(\sqrt{a})$ is a CM field (because $a$ is totally negative), and the pair $(H_\eta, q)$ is admissible.
\end{proof}

Using the previous lemma, we fix a totally odd quadratic character $\eta\colon \Gal(\bar{F}/F) \ontoo \{\pm 1\}$ and a prime $q$ such that $(H_\eta, q)$ is admissible.

\begin{lemma}\label{lemma: even quad character}
	Suppose that $p$ is an odd rational prime that splits completely in $F$ as $p\cO_F = \mathfrak p_1 \cdots \mathfrak p_d$. Then, there exists a totally even quadratic character $\theta\colon \Gal(\bar{F}/F) \too \{ \pm 1\} \subset \C^\times$ unramified at every prime above $p$ such that 
	\[
	(\theta(\sigma_{\mathfrak p_1}), \dots, \theta(\sigma_{\mathfrak p_d})) = (1, -1, \dots, -1).
	\]
\end{lemma}
\begin{proof}
	The construction is analogous to the one made in the proof of the previous lemma, with the difference that now we require that $a$ is totally positive. 
\end{proof}

\begin{proposition}\label{prop: CM cyclic extensions contained in composite of admissible ones}
	Any finite CM extension $H$ with $H/F$ Galois cyclic is contained in the compositum of three cyclic CM extensions $H_1, H_2, H_3$ that are admissible. 
\end{proposition}
\begin{proof}
	Choose a totally odd continuous character $\chi \colon \Gal(\bar{F}/F) \to \C^\times$ so that $H = H_\chi$. Recall that we fixed a totally odd quadratic character $\eta$ and an odd rational prime $q$ such that $(H_\eta, q)$ is admissible (using Lemma \ref{lemma: odd quadratic character}). Fix an odd rational prime $p$ such that it splits completely in $F$ as $p\cO_F = \mathfrak p_1 \cdots \mathfrak p_d$ and
	\[
	\chi(\sigma_{\mathfrak p_i}) = \eta(\sigma_{\mathfrak p_i}) = 1 \text{ for all $i$}.
	\]
	Note that such a prime exists by Chebotarev, as it is enough to choose an odd rational prime that splits completely in $H_\chi H_\eta$.
	Now, we can apply Lemma \ref{lemma: even quad character} with the prime $p$ to choose $\theta$ an even quadratic character of $\Gal(\bar{F}/F)$ such that 
	\[
	(\theta(\sigma_{\mathfrak p_1}), \dots,\theta(\sigma_{\mathfrak p_d}) ) = (1, -1, \dots, -1).
	\]
	Consider the totally odd characters of $\Gal(\bar{F}/F)$
	\[
	\psi \coloneq \chi \theta, \ \nu \coloneq \eta\theta.
	\]
	Using that $\theta$ and $\eta$ are quadratic, we deduce  
	\[
	\chi = \psi \nu \eta. 
	\]
	Therefore,
	\[
	H_\chi \subset H_\psi H_\nu H_\eta.
	\]
	Moreover, the pairs $(H_\psi, p), (H_\nu, p)$ and $(H_\eta, q)$ are admissible and we are done.
\end{proof}
Recall that for every admissible pair $(H,p_H)$, we fixed a prime $\mathfrak P_H$ of $H$ with $H_{\mathfrak P_H} \simeq \Q_{p_H}$ and a Gross--Stark unit $u_{\mathfrak P_H}(H) \in H$ in Definition \ref{def: fixing GS unit for admissible pairs}. Such a Gross--Stark unit can be written in terms of the derivative of a $p_H$-adic $\zeta$-function (up to roots of unity) by Corollary \ref{cor: formula GS units when F_fp = Qp}. We can now prove our main result.

\begin{theorem}\label{thm: construction of Fab}
	Consider the same notation as above. We have 
	\begin{equation}\label{eq: expression for Fab}
		\begin{split}
			F^{\mathrm{ab}} & = F\left(\sqrt{\alpha_1} , \dots, \sqrt{\alpha_{d}}, \{ u_{\mathfrak P_H}(H) \}_{H}  \right) \\ & = F\left(\sqrt{\alpha_1} , \dots, \sqrt{\alpha_d}, \{ \exp_{p_H}(-\zeta_{p_H}'(1, 0)) \}_{H}\right),
		\end{split}
	\end{equation}
	where $H$ runs over all admissible fields and $p_H$ is a fixed rational prime so that $(H,p_H)$ is an admissible pair.
\end{theorem}
\begin{proof}
	We begin by showing the first equality. Let $K$ be a finite abelian extension of $F$. We will see that it is contained in the field on the right-hand side of \eqref{eq: expression for Fab}. Observe that it is enough to show the result when $K$ contains $\sqrt{\alpha_1}, \dots, \sqrt{\alpha_d}$, so we assume that. By Lemma \ref{lemma: from CM to general abelian extensions}, if we let $H$ be the maximal CM extension of $F$ contained in $K$, we have 
	\[
	K = H(\sqrt{\alpha_1}, \dots, \sqrt{\alpha_d}).
	\]
	It is then enough to show that $H$ is contained in the right hand side of \eqref{eq: expression for Fab}. By Lemma \ref{lemma: from CM to CM cyclic}, we can now suppose that $H$ is a CM extension such that $\Gal(H/F)$ is cyclic. Now, Proposition \ref{prop: CM cyclic extensions contained in composite of admissible ones} implies that
	\[
	H \subset H_1 H_2 H_3
	\]
	with $H_i$ a CM field with $\Gal(H_i/F)$ cyclic and admissible. For every $i$, we have fixed an odd rational prime $p_{H_i}$ so that $(H_i, p_{H_i})$ is admissible. Finally, for each of the cyclic extensions $H_i$, we have 
	\[
	H_i = F( u_{\mathfrak P_{H_i}}(H_i))
	\]
	by Proposition \ref{prop: power of Brumer-Stark generates cyclic CM abelian extn of F} (see also \eqref{eq: H = F(u) for H admissible}). This implies that for every $i$, $H_i$ is contained in the right-hand side of \eqref{eq: expression for Fab} and therefore so is $H$, concluding the proof of the first equality.
	
	The second equality follows from the first one and Corollary \ref{cor: formula GS units when F_fp = Qp}. Indeed, since Corollary \ref{cor: formula GS units when F_fp = Qp} gives a formula for Gross--Stark units correct up to roots of unity in $\Q_p^\times$ (which belong to $F^{\mathrm{ab}}$), and since the powers of $p_H$ in this formula are rational, we deduce  
	\[
	F\left(\sqrt{\alpha_1} , \dots, \sqrt{\alpha_d}, \{ \exp_{p_H}(-\zeta_{p_H}'(1, 0)) \}_{H}\right) \subset F^{\mathrm{ab}},
	\]
	where here and for the rest of the proof, $H$ runs over admissible fields. Moreover, the same argument to prove the first equality (but using Proposition \ref{prop: power of Brumer-Stark generates cyclic CM abelian extn of F} with $t = p_H-1$), shows that
	\[
	\begin{split}
		F^{\mathrm{ab}} & = F\left(\sqrt{\alpha_1} , \dots, \sqrt{\alpha_{d}}, \{ u_{\mathfrak P_H}(H)^{p_H-1} \}_{H}  \right)  \\ & =   F\left(\sqrt{\alpha_1} , \dots, \sqrt{\alpha_d}, \{ \exp_{p_H}(-(p_H-1)\zeta_{p_H}'(1, 0)) \}_{H}\right) \\ & \subseteq F(\sqrt{\alpha_1}, \dots, \sqrt{\alpha_d}, \{ \exp_{p_H}(-\zeta_{p_H}'(1, 0)) \}_{H}) \subseteq F^{\mathrm{ab}},
	\end{split}
	\]
	where we used Corollary \ref{cor: formula GS units when F_fp = Qp} in the second equality, noting that the factors that are powers of $p_H$ belong to $\Q^\times$. From there, we deduce that all inclusions are equalities, and we are done.
\end{proof}

\begin{remark}
    Here, we do use the Brumer--Stark conjecture in a minor way to make exponents integral; however, this is not necessary if one only wishes to obtain any units sufficient to generate $F^{\mathrm{ab}}$: we refer the reader to Appendix \ref{appendix: removing dependency on BS} for this argument.
\end{remark}

\subsection{Construction of finite abelian extensions}

Let $K$ be a finite abelian extension of $F$ such that $\sqrt{\alpha_i} \in K$ for every $i = 1, \dots, d$. In this section, we present a variant of the ideas presented above for constructing $K$, which uses only one finite rational prime $p$. The main difference with the previous section is that, in order to use a single rational prime $p$, we use an additional square root of an element in $F$.

As a consequence of Lemma \ref{lemma: from CM to CM cyclic} and Lemma \ref{lemma: from CM to general abelian extensions}, we can write 
\[
K = H(\sqrt{\alpha_1}, \dots, \sqrt{\alpha_d}),
\]
where $F \subset H \subset K$ is the maximal CM extension contained in $K$, which is the compositum of all its cyclic CM subextensions 
\[
H = H_{\chi_1}H_{\chi_2}\cdots H_{\chi_t}.
\]
Note that we are describing the cyclic CM subfields of $H$ via totally odd continuous finite order characters $\chi_i \colon \Gal(\bar{F}/F)\to \C^\times$.

Fix an odd rational prime $p$ that splits completely in $K$. Therefore, $p\cO_F = \mathfrak p_1 \cdots \mathfrak p_d$ and 
\[
\chi_i(\sigma_{\mathfrak p_j}) = 1 \ \text{ for every $i, j$}.
\]
Let $r \in \Z/p\Z$ a quadratic non-residue and choose $a \in \cO_F$ a totally positive element such that 
\[
a \equiv 1 \mod \mathfrak p_1, \ a \equiv r \mod \mathfrak p_j, \ \text{ for every $j \geq 2$}.
\]
Consider the totally even character $\theta$ defined as 
\[
\theta\colon \Gal(\bar{F}/F) \ontoo \Gal(F(\sqrt{a})/F) \xlongrightarrow{\sim} \{ \pm 1\}.
\]
Observe that $p$ is unramified in $F(\sqrt{a})$ and 
\[
(\theta(\sigma_{\mathfrak p_1}), \dots, \theta(\sigma_{\mathfrak p_d})) = (1, -1, \dots, -1).
\]
\begin{definition}
    For every $i = 1, \dots, t$, consider the totally odd character $\psi_i \coloneq \chi_i \theta$ and consider the corresponding CM cyclic extension $H_{\psi_i}$.
\end{definition}
Observe that for every $i$, we have that $(H_{\psi_i}, p)$ is an admissible pair, as 
\[
\psi_i(\sigma_{\mathfrak p_1}) = 1, \ \psi_i(\sigma_{\mathfrak p_j}) = -1, \text{ for all $j \geq 2$}.
\]
For every $i = 1, \dots, t$, we now fix a Gross--Stark $\mathfrak p_1$-unit generating $H_{\psi_i}$ over $F$. For that, let
\[
S_i \coloneq \{ \mathfrak p' \mid p \} \cup S_{\mathrm{min}}(H_{\psi_i}/F), \ R_i \coloneq S_i - \{\mathfrak p_1\}, 
\]
and let $T$ be a finite set of places of $F$ disjoint from every $S_i$ and satisfying Assumption \ref{assumption on T}. Fix a prime ideal $\mathfrak P$ of $K(\sqrt{a})$ above $\mathfrak p_1$. For every $i = 1, \dots, t$, it determines a prime ideal $\mathfrak P_i$ of $H_{\psi_i}$ above $\mathfrak p_1$. We can then consider the Gross--Stark unit
\[
u_i \coloneq u_{\mathfrak P_i, S_i, T}(H_{\psi_i}) \in H_{\psi_i}.
\]
By Corollary \ref{cor: formula GS units when F_fp = Qp}, there is an exact $p$-adic analytic formula for $w_i \coloneq u_i^{p-1}$. Since $\psi_i = \chi_i \theta$, we have that $H_{\chi_i} \subset H_{\psi_i}(\sqrt{a})$. Moreover, $H_{\psi_i} = F(w_i^t)$ for every $t \in \Z_{\geq 1}$.
\begin{lemma}\label{lemma: beta is in H_chi_i}
    We have $\sqrt{a}(w_i - w_i^{-1}) \in H_{\chi_i}$.
\end{lemma}
\begin{proof}
    Observe that $H_{\psi_i}(\sqrt{a})$ is Galois over $H_{\chi_i}$. Let $\tau \in \Gal(H_{\psi_i}(\sqrt{a})/H_{\chi_i})$. We will see that $\sqrt{a}(w_i - w_i^{-1})$ is fixed by $\tau$. For that, observe that $\psi_i(\tau) = \theta(\tau) \in \{ \pm 1\}$ and consider the following cases: 
    \begin{enumerate}
        \item Case 1: $\psi_i(\tau) = \theta(\tau) = 1$. Since $\theta(\tau) = 1$, we have that $\tau(\sqrt{a}) = \sqrt{a}$. On the other hand, $\psi_i(\tau) =1$ implies that $\tau$ fixes $H_{\psi_i}$, and in particular it fixes $w_i$. Thus, $\tau(\sqrt{a}(w_i - w_i^{-1})) =\sqrt{a}(w_i - w_i^{-1})$ as desired.
        
        \item Case 2: $\psi_i(\tau) = \theta(\tau) = -1$. Since $\theta(\tau) = -1$, we have $\tau(\sqrt{a}) = - \sqrt{a}$. On the other hand, $\psi_i(\tau) = -1$ and $\psi_i\colon \Gal(H_{\psi_i}/F) \into \C^\times$ injective implies that the restriction of $\tau$ to $H_{\psi_i}$ is equal to complex conjugation in $\Gal(H_{\psi_i}/F)$. Since Gross--Stark units belong to the $(-1)$-eigenspace for complex conjugation, $\tau(w_i) = w_{i}^{-1}$. Thus, 
        \[
        \tau(\sqrt{a}(w_i - w_i^{-1})) = -\sqrt{a}(w_i^{-1}- w_i) = \sqrt{a}(w_i - w_i^{-1}).
        \]
    \end{enumerate}    
\end{proof}
\begin{proposition}
    For every $i$, we have 
    \[
    H_{\chi_i} = F(\sqrt{a}(w_i - w_i^{-1})).
    \]
\end{proposition}
\begin{proof}    
    Let $\beta \coloneq \sqrt{a}(w_i - w_i^{-1}) \neq 0$ and denote by $H_{\chi_i}^+$ the maximal totally real subfield of $H_{\chi_i}$.  We will see that $\beta^2$ generates $H_{\chi_i}^+$. This implies the desired result as $\beta \not \in H_{\chi_i}^+$ but $\beta \in H_{\chi_i}$ by Lemma \ref{lemma: beta is in H_chi_i}.

    Observe that $H_{\psi_i}^+= H_{\chi_i}^+$, i.e. $H_{\psi_i}$ and $H_{\chi_i}$ have the same maximal totally real subfield, as $\psi_i^2 = \chi_i^2$. Now, Proposition \ref{prop: power of Brumer-Stark generates cyclic CM abelian extn of F} implies $H_{\psi_i} = F(w_i^2)$. Moreover, if $s = w_i^2 + w_i^{-2}$, we observe that $s$ is fixed by complex conjugation and $w_i^2$ satisfies the equation
    \[
    X^2 - sX +  1 =0.
    \]
    Therefore, $[H_{\psi_i} : F(s)] \leq 2$. Since $F(s) \subseteq H_{\psi_i}^+$, and $H_{\psi_i}$ is a CM field, we conclude that $[H_{\psi_i} : F(s)] = 2$ and $H_{\psi_i}^+ = F(s)$. In particular, $H_{\chi_i}^+ = F(w_i^2 + w_i^{-2})$. Finally, it is a calculation to verify that $F(\beta^2) = F(w_i^2 + w_i^{-2}) = H_{\chi_i}^+$ and we are done. 
\end{proof}
Combining the two results above, we obtain the desired construction of $K$.
\begin{corollary}\label{cor: construction finite abelian extension only 1 prime}
    Let $K$ be a finite abelian extension of $F$ such that $\sqrt{\alpha_i} \in K$ for every $i$. Consider the same notation as above. In particular, let $H_{\chi_1}, \dots, H_{\chi_t}$ be all the CM cyclic subextensions of $K$, let $p$ be an odd rational prime that splits completely in $K$, let $\theta$ be the fixed even quadratic character, and let $u_i \in H_{\chi_i\theta}$ be the fixed Gross--Stark $p$-unit. Then,
    \[
    \begin{split}
    K & = F\left(\sqrt{\alpha_1} ,\dots, \sqrt{\alpha_d}, \{ \sqrt{a}(u_i^{p-1} - u_i^{-(p-1)}) \}_{i = 1}^t\right),
    \end{split}
    \]
    where 
    \[
    u_i^{p-1} = p^{(p-1)\zeta_{R_i,T}(H_{\chi_i\theta}/F, 1,0)} \exp_p(-(p-1) \zeta_{p, S_i,T}'(H_{\chi_i\theta}/F, 1, 0)).
    \]
\end{corollary}

\section{Formulas for Gross--Stark units for cyclic totally real fields}\label{sec: The Gross--Stark unit u is in Qp}

Let $F$ be a totally real cyclic extension of $\Q$. Let $H$ be a CM abelian extension of $F$ such that $H$ is Galois over $\Q$. Suppose that there is a rational prime $p$ that is inert in $F$ and such that $\fp \coloneq p\cO_F$ splits completely in $H$. Denote $\cO_H[1/\mathfrak p]^\times_-$ simply by $\cO_H[1/p]^\times_-$. Recall that $\mathfrak P$ is a prime of $H$ above $\fp$. Let $S$ be a finite set of places of $F$ containing $\{ \mathfrak p\} \cup S_{\mathrm{min}}(H/F)$, and stable under $\Gal(F/\Q)$. Finally, let $T$ be an auxiliary set of places of $F$ disjoint from $S$, $\Gal(F/\Q)$-stable, and satisfying Assumption \ref{assumption on T}.  

We can then consider the Gross--Stark units $\sigma(u) \coloneq \sigma(u_{\mathfrak P, S, T}) \in \cO_H[1/p]^\times_-$, characterized by the conditions in Theorem \ref{thm: Brumer--Stark}, where $\sigma \in G \coloneq \Gal(H/F)$. Via the inclusions 
\[
H \subset H_\fP = F_\fp,
\]
we can view $\sigma(u) \in F_\fp$. In this section, we prove that if $\sigma \in G$ is fixed by $\Gal(F/\Q)$, we have that $\sigma(u) \in \Q_p$. Note that in this case, $F_\mathfrak p \neq \Q_p$. Regardless, we deduce a formula for $u$ in terms of derivatives of $p$-adic $L$-functions as a consequence of this observation.

\subsection{Local rationality of Gross--Stark units} We begin with a lemma on partial zeta functions.

\begin{lemma}\label{lemma: zeta(sigma) = zeta(c sigma c^{-1})}
    Let $\tau \in \Gal(H/\Q)$ and let $\sigma \in \Gal(H/F)$. We have
    \[
    \zeta_{R, T}(\sigma, s) = \zeta_{R, T}(\tau \sigma \tau^{-1}, s). 
    \]
\end{lemma}
\begin{proof}
    We begin by proving that $\zeta_{R}(\sigma, s) = \zeta_{R}(\tau \sigma \tau^{-1}, s)$: note that if $\mathfrak a$ is an integral ideal of $F$ prime to $R$, then ${\tau}^{-1}(\mathfrak a)$ is another integral ideal of $F$ and $\sigma_{{\tau}^{-1}(\mathfrak a)} = {\tau}^{-1} \sigma_{\mathfrak a} {\tau}$. From there, for $\mathrm{Re}(s) \gg 0$
	\[
	\zeta_R( {\tau} \sigma {\tau}^{-1} , s ) = \sum_{ \substack{ (\mathfrak a, R) = 1 \\ \sigma_{\mathfrak a} = {\tau} \sigma {\tau}^{-1} }  } \Norm \mathfrak a ^{-s} = \sum_{ \substack{ (\mathfrak a,R) = 1  \\ \sigma_{ \tau^{-1}(\mathfrak a) } = \sigma }   } \Norm \mathfrak a^{-s} = \sum_{ \substack{ (\mathfrak a,R) = 1 \\ \sigma_{\mathfrak a} = \sigma } } \left( \Norm \tau(\mathfrak a)\right)^{-s} = \zeta_R(\sigma, s), 
	\] 
	where the last equality follows from the fact that $\tau$ preserves the set of integral ideals of $F$ prime to $R$ (as $R = S - \{\mathfrak p \}$ is Galois stable), and also preserves ideal norm. For various $\sigma\in G$, these equalities yield an identity in the group ring 
    \begin{equation}\label{eq: zeta_R(sigma)[sigma] and conj by tau}
    \sum_{\sigma \in G} \zeta_R(\sigma , s)[\sigma] = \sum_{\sigma \in G} \zeta_R(\sigma, s)[\tau \sigma \tau^{-1}].
    \end{equation}
    Now, recall that $\zeta_{R,T}(\sigma, s)$ is characterized by the equation in the group ring 
    \[
    \sum_{\sigma \in G } \zeta_{R,T}(\sigma, s)[\sigma] = \prod_{\eta \in T} ( 1 - [\sigma_\eta] \Norm \eta^{1- s}) \sum_{\sigma \in G} \zeta_R(\sigma, s)[\sigma]. 
    \]
    The terms on the right-hand side are fixed under the automorphism of the group ring induced by the conjugation action of $\tau$. Indeed, this follows from \eqref{eq: zeta_R(sigma)[sigma] and conj by tau} and from the fact that $T$ is $\Gal(F/\Q)$-stable. From there, we deduce that the left-hand side is fixed under the automorphism of the group ring induced by the conjugation action of $\tau$, whence the result.
\end{proof}

We now study the Galois action on Gross--Stark units. Denote by $D_{\mathfrak P} \subset \Gal(H/\Q)$ the decomposition subgroup at $\mathfrak P$. Note that $\Gal(H/\Q)$, and therefore $D_\fP$, act on $\cO_H[1/p]^\times_-$.

\begin{theorem}\label{thm: eta(sigma_a u) = eta(u) in Up}
	Let $u$ be the Gross--Stark unit fixed above and let $\sigma \in \Gal(H/F)$. For every ${\tau} \in D_\fP$, we have $\tau(\sigma u) = (\tau \sigma \tau^{-1}) u$ in $\cO_H[1/p]^\times_{-}$.
\end{theorem}
\begin{proof}
	We will use the uniqueness property determining Gross--Stark units given in Theorem \ref{thm: Brumer--Stark}. Note that $\tau \sigma(u) \in \cO_H[1/p]^\times_-$ and $\tau \sigma(u) \equiv 1 \mod T$, as $\tau$ permutes the elements of $T$. Moreover, for every $\sigma' \in \Gal(H/F)$, observe that
	\[
	\begin{split}
	\ord_{\fP}(\sigma' \tau \sigma(u)) & = \ord_{\fP}(\tau \tau^{-1} \sigma' \tau \sigma (u)) \\ & = \ord_{\fP}(\tau^{-1} \sigma' \tau \sigma (u)) \\ & = \zeta_{R,T}(\tau^{-1} \sigma'\tau \sigma , 0) \\ & = \zeta_{R,T}(\sigma' \tau \sigma \tau^{-1} , 0) \\ & = \ord_{\fP}(\sigma' \tau \sigma \tau^{-1} (u)), 
	\end{split}
	\]
	where we used that $\tau(\fP) = \fP$ in the second equality, Theorem \ref{thm: Brumer--Stark} in the third and the final equalities, and Lemma \ref{lemma: zeta(sigma) = zeta(c sigma c^{-1})} in the penultimate equality. Then the uniqueness property implies that $\tau \sigma(u) = (\tau \sigma \tau^{-1})(u)$ in $\cO_H[1/p]^\times_-$ as desired. 
\end{proof}

The theorem above leads to the proof of the first part of Theorem \ref{thm: main}.

\begin{corollary}\label{cor: sigma(u) in Qp if sigma is Gal(F/Q)-stable}
	Let $u \in \cO_H[1/p]^\times_-$ be the Gross--Stark unit given above. For every $\sigma \in \Gal(H/F)$ that is $\Gal(F/\Q)$-fixed, the image of $\sigma(u) \in H \subset H_{\fP}$ belongs to $\Q_p$.
\end{corollary}
\begin{proof}
	We will see that for every $\tilde{\tau} \in \Gal(H_\fP/\Q_p)$, we have $\tilde{\tau}\left( \sigma (u) \right) = \sigma (u)$. Consider the isomorphism given by extending an automorphism in $D_\fP \subset \Gal(H/\Q)$ to $H_{\fP}$,
	\[
	D_\fP \xlongrightarrow{\sim} \Gal(H_\fP / \Q_p), \ \tau \mapstoo \tilde{\tau}.
	\]
	Then, since $\sigma(u) \in H \subset H_{\mathfrak P}$, we have 
    \[
    \tilde{\tau}\sigma(u) = \tau\sigma(u) = \sigma(u),
    \]
    where the first equality follows from the isomorphism $D_\fP \simeq \Gal(H_{\fP}/\Q_p)$ and the second one from Theorem \ref{thm: eta(sigma_a u) = eta(u) in Up} in the case that $\tau \sigma \tau^{-1} = \sigma$.     
\end{proof}

\subsection{Explicit formula for Gross--Stark units} As a consequence of Corollary \ref{cor: sigma(u) in Qp if sigma is Gal(F/Q)-stable} and the Gross--Stark conjecture, Theorem \ref{thm: Gross--Stark}, we deduce that if $\sigma \in \Gal(H/F)$ is $\Gal(F/\Q)$-fixed
\[
\zeta_{p, S, T}'(\sigma, 0)  = -[F:\Q]\log_p(\sigma(u)).
\]
In this subsection, write $q = p$ if $p$ is odd, or $q = 4$ if $p = 2$. As a consequence of the previous equality we obtain
\begin{equation}\label{eq: formula for log_p(sigma(u))}
\log_p(\sigma(u)) = -\frac{1}{[F:\Q]}\zeta_{p, S, T}'(\sigma, 0) \in q\Z_p.
\end{equation}
Thus, the right hand side of \eqref{eq: formula for log_p(sigma(u))} belongs to the domain of the $p$-adic exponential map $\exp_p \colon q\Z_p \to \Z_p$.
\begin{theorem}\label{thm: formula for GS units in terms of zeta_p'}
    Let $\sigma \in \Gal(H/F)$ be a $\Gal(F/\Q)$-fixed element. Let $u \in \cO_H[1/p]^\times_-$ be the Gross--Stark unit described in the introduction of Section \ref{sec: The Gross--Stark unit u is in Qp}. We have that, up to a root of unity in $\Q_{p}^\times$,
    \[
    \sigma(u) = p^{\zeta_{R, T}(\sigma, 0)} \exp_p\left(  -\frac{1}{[F:\Q]}\zeta_{p, S, T}'(\sigma , 0)     \right).
    \]
\end{theorem}
\begin{proof}
    By applying $\exp_p$ to both sides of \eqref{eq: formula for log_p(sigma(u))}, we obtain a formula for $\sigma(u) \in \Q_p^\times$ correct up to powers of $p$ and roots of unity in $\Q_p^\times$. On the other hand, Theorem \ref{thm: Brumer--Stark} specifies the $p$-adic valuation of $\sigma(u) \in \Q_p^\times$.
\end{proof}


\appendix
\section{Removing the dependency on Brumer--Stark}\label{appendix: removing dependency on BS}
In this appendix, we briefly explain how the construction of $F^{\mathrm{ab}}$ given in Theorem \ref{thm: construction of Fab} can be adapted to rely only on the (rational) rank-one Gross--Stark conjecture, without invoking the full power of the Brumer--Stark conjecture (Theorem \ref{thm: Brumer--Stark}). The latter result is deeper and has a more technical proof, so we find this to be of theoretical interest. 

We consider the same notation as in Section \ref{sec: Brumer--Stark, Gross--Stark, and statement}. We begin by recalling the following proposition of Gross \cite[Proposition 3.8]{Gross1981padicL}:

\begin{proposition}\label{prop: Gross proposition on p units}
    There is a unique $u_{\mathfrak P, S,T} \in \cO_H[1/\mathfrak p]_-^\times \otimes \Q$ such that 
    \[
    \ord_{\mathfrak P}(\sigma(u_{\mathfrak P, S ,T} )) = \zeta_{R,T}(\sigma, 0) \text{ for all } \sigma \in G.
    \]
\end{proposition}
Note that the previous proposition is weaker than the Brumer--Stark conjecture, as it only ensures that the element $u_{\mathfrak P, S, T}$ is a virtual $p$-unit, i.e. an element in $\cO_H[1/\mathfrak p]^\times_- \otimes \Q$, as opposed to an element in $\cO_H[1/\mathfrak p]^\times_-$. 

The following proposition gives an explicitly computable positive integer such that raising the virtual unit to this integer yields an element in $\cO_H[1/\mathfrak p]^\times_-$. 

\begin{proposition}\label{prop: a power of GS virtual unit is a unit}
    Let $h$ denote the class number of $H$. There exists an element $v_{\mathfrak P, S, T} \in \cO_H[1/\mathfrak p]^\times_-$, unique up to a root of unity in $H$, such that 
    \[
	\ord_{\mathfrak P}(\sigma(v_{\mathfrak P, S, T})) = h\zeta_{R, T}(\sigma, 0) \text{ for all } \sigma \in G.
	\]
    In particular, $v_{\mathfrak P, S, T} = (u_{\mathfrak P, S ,T})^{h}$ in $\cO_H[1/\mathfrak p]^\times_- \otimes \Q$.
\end{proposition}
\begin{proof}
    Let 
    \[
    \Theta_{R,T} \coloneq \sum_{\sigma \in G}\zeta_{R,T}(\sigma,0)[\sigma^{-1}] \in \Z[G].
    \]
    The minus property of the zeta values gives
    \[
    c \Theta_{R,T} = -\Theta_{R,T}
    \]
    for every complex conjugation $c \in G$. Now, choose $\alpha \in H$ such that 
    \[
    (\alpha) = \mathfrak P^h.
    \]
    Then, 
    \[
    v_{\mathfrak P, S, T} = \alpha^{\Theta_{R,T}} = \prod_{\sigma \in G} \sigma^{-1}(\alpha)^{ \zeta_{R,T}(\sigma,0) }
    \]
    satisfies the desired conditions. Moreover, it is unique up to global units in $H$ that belong to the $(-1)$-eigenspace for every complex conjugation, i.e. up to a root of unity in $H$.
\end{proof}

Consider the same notation as in the proposition above. In particular, fix  $v_{\mathfrak P, S, T} \in \cO_H[1/\mathfrak p]^\times_-$ satisfying the condition of Proposition \ref{prop: a power of GS virtual unit is a unit}. Suppose that $p$ is odd and $F_\mathfrak p = \Q_p$. It then follows from Theorem \ref{thm: Gross--Stark} and Remark \ref{rmk: on the rational Gross--Stark} that 
\[
v_{\mathfrak P, S, T}^{p-1} =  p^{(p-1)h\zeta_{R, T}(1,0)}\exp_p(-(p-1)h\zeta_{p,S,T}'(1,0)).
\]

Finally, the class number $h(H)$ of any abelian extension $H$ of $F$ can be bounded explicitly in terms of its conductor and invariants that depend only on $F$ (which can be calculated explicitly).
For instance, this can be done using the analytic class number formula for $H$. Indeed, on the one hand, the residue of $\zeta_H(s)$ can be calculated using Artin formalism only in terms of $L$-functions of $F$. This leads to a bound for $h(H)R(H)$ (as the degree of $H$ can be bounded in terms of its conductor), where $R(H)$ denotes the regulator of $H$. Finally, using a lower bound for the regulator of a number field, we obtain an upper bound for the class number $h(H)$, and from there, it is possible to compute explicitly a multiple of $h(H)$ (e.g. $B!$ for an integer upper bound $B$ for $h(H)$).

Thus, it follows by the argument of Tate cited in Proposition \ref{prop: power of Brumer-Stark generates cyclic CM abelian extn of F} (which also applies to $v_{\mathfrak P, S,T}$, since its valuations are a positive integer multiple of the corresponding partial $\zeta$-values) and Proposition \ref{prop: a power of GS virtual unit is a unit} that the $p$-units appearing in Theorem \ref{thm: construction of Fab} can be replaced by an explicit power of $v_{\mathfrak P, S , T}$, which can be written in terms of $p$-adic $\zeta$-functions.
	
\printbibliography

\end{document}